\documentclass[11pt,a4paper]{amsart}
\usepackage[utf8]{inputenc}
\usepackage[T1]{fontenc}
\usepackage{amsmath,amssymb,amsthm,mathrsfs,mathtools}
\usepackage[margin=2.0cm]{geometry}
\usepackage{enumitem}
\usepackage{xcolor}
\usepackage[colorlinks=true,linkcolor=blue!50!black,citecolor=blue!50!black,urlcolor=blue!50!black]{hyperref}

\newcommand{\g}{\mathfrak{g}}

\newcommand{\n}{\mathfrak{n}}
\newcommand{\p}{\mathfrak{p}}
\renewcommand{\t}{\mathfrak{t}}
\newcommand{\osp}{\mathfrak{osp}}
\newcommand{\sltwo}{\mathfrak{sl}(2)}
\newcommand{\Vect}{\mathrm{Vect}}
\newcommand{\K}{\mathcal{K}}
\newcommand{\F}{\mathfrak{F}}
\newcommand{\D}{\mathfrak{D}}
\newcommand{\Fh}{\widehat{\mathfrak{F}}}
\newcommand{\Dh}{\widehat{\mathfrak{D}}}
\newcommand{\Dp}{\mathfrak{D}^{\mathrm{pol}}}
\newcommand{\Dc}{\mathfrak{D}^{\mathrm{cont}}}
\newcommand{\Oh}{\widehat{\mathcal{O}}}
\newcommand{\Lie}{\mathfrak{L}}
\newcommand{\eb}{\bar\eta}
\newcommand{\C}{\mathbb{C}}
\newcommand{\R}{\mathbb{R}}
\newcommand{\N}{\mathbb{N}}
\newcommand{\Hom}{\mathrm{Hom}}
\newcommand{\Ext}{\mathrm{Ext}}
\newcommand{\Tor}{\mathrm{Tor}}
\newcommand{\Coind}{\mathrm{Coind}}
\newcommand{\ev}{\mathrm{ev}}
\newcommand{\Hr}{\mathrm{H}}
\newcommand{\Dlm}{\mathfrak D_{\lambda,\mu}}

\theoremstyle{plain}
\newtheorem{theorem}{Theorem}[section]
\newtheorem{lemma}[theorem]{Lemma}
\newtheorem{proposition}[theorem]{Proposition}
\newtheorem{corollary}[theorem]{Corollary}
\theoremstyle{remark}
\newtheorem{remark}[theorem]{Remark}

\numberwithin{equation}{section}

\title[\texorpdfstring{$\osp(2|2)$}{osp(2|2)}-Cohomology]{Cohomology of \texorpdfstring{$\osp(2|2)$}{osp(2|2)} with coefficients in differential operators on \texorpdfstring{$\R^{1|2}$}{R^{1|2}}}


\begin{document}

\author[Ben Ammar]{Mabrouk Ben Ammar}
\address{Universit\'e de Sfax, Facult\'e des Sciences, D\'epartement de Math\'ematiques, Laboratoire AGTS LR11ES53, BP 802, 3038 Sfax, Tunisie.}
\email{mabrouk.benammar@gmail.com}

\author[Mtawaa]{Wafa Mtawaa}
\address{Department of Mathematics, Faculty of Sciences of Tunis, University of Tunis El Manar, LR Analyse Non-Lin\'eaire et G\'eom\'etrie LR21ES08, El Manar 2, 2092 Tunis, Tunisia.}
\email{mtawaa.wafa@yahoo.fr}

\begin{abstract}
We compute, in every degree, the cohomology of $\osp(2|2)$ with coefficients in the space $\D^{\,2}_{\lambda,\mu}$ of linear differential operators between weighted densities on $\R^{1|2}$. The first-degree result of Ben Fraj and Boujelbene is recovered; the groups in degrees two and three are new, and the cohomology vanishes from degree four on. We give explicit representatives of all classes and the cup-product structure: an exterior algebra on two generators when $\mu=\lambda$, and a free module of rank two over it in the resonant case. 
\end{abstract}

\maketitle


\section{Introduction}

The cohomology $\Hr^\bullet(\g,V)$ of a Lie (super)algebra $\g$ with coefficients in a $\g$-module $V$ has a concrete meaning in low degrees: $\Hr^1$ classifies infinitesimal deformations of a module structure, and $\Hr^2$ is the natural home of the obstructions to integrating them. Let $\mathcal F_\lambda=\{f(dx)^\lambda\mid f\in C^\infty(\R)\}$ be the space of $\lambda$-densities on $\R$ and $\mathcal D_{\lambda,\mu}$ the space of linear differential operators from $\mathcal F_\lambda$ to $\mathcal F_\mu$; on $\R^{1|n}$ we write $\F^n_\lambda$ and $\D^n_{\lambda,\mu}$. The groups $\Hr^\bullet(\sltwo,\mathcal D_{\lambda,\mu})$, where $\sltwo=\langle\partial_x,x\partial_x,x^2\partial_x\rangle\subset\Vect(\R)$, were computed by Lecomte~\cite{Lec} and underlie the deformation theory of the module of symbols $\mathcal S_{\mu-\lambda}=\bigoplus_{k\geq 0}\mathcal F_{\mu-\lambda-k}$~\cite{ABFO,AALO,NR}.

The supergeometric analogue replaces $\R$ by $\R^{1|n}$ with its contact form $\sigma_n=dx+\sum_{i=1}^n\theta_i\,d\theta_i$, and $\sltwo$ by $\osp(n|2)\subset\K(n)$, the contact vector fields on $\R^{1|n}$ forming $\K(n)$. For $n=1$, Basdouri and Ben Ammar~\cite{BBA} computed $\Hr^1(\osp(1|2),\D^1_{\lambda,\mu})$. For $n=2$, Ben Fraj~\cite{BF} treated $\K(2)$, and Ben Fraj and Boujelbene~\cite{BFBo} proved
\begin{equation}\label{eq:H1BFB}
\Hr^1(\osp(2|2),\D^2_{\lambda,\mu})
\simeq
\begin{cases}
\R^2, & \text{if }\mu=\lambda,\\[1mm]
\R^3, & \text{if }(\lambda,\mu)=(-\frac k2,\frac k2),\ k\in\N\setminus\{0\},\\[1mm]
0, & \text{otherwise},
\end{cases}
\end{equation}
by relative cohomology with respect to $\osp(1|2)$. This strategy becomes heavy in degree two, since it requires $\mathrm{H}^2(\osp(1|2),\D^1_{\lambda,\mu})$, a classification of invariant trilinear differential operators, and a Hochschild--Serre spectral sequence.

We follow a different route, which handles all degrees at once and uses the geometry of $\R^{1|2}$ at the origin. Filtering $\D^2_{\lambda,\mu}$ by the order of the operators, we relate its cohomology to that of modules coinduced from the isotropy superalgebra $\g_0$ of the origin (jet modules for formal coefficients, a weight decomposition for polynomial ones, and the vanishing of the flat part for smooth ones). By the Eckmann--Shapiro lemma the problem reduces to $\Hr^\bullet(\g_0,M)$ with $M=M_{\lambda,\mu}$ the jet module. Here $\g_0=\t\ltimes\n$, where $\t$ is the two-dimensional torus spanned by the Euler field and the rotation of the odd variables, and $\n$ is nilpotent. The enveloping algebra $U(\n)$ is quadratic monomial, hence Koszul, and $\t$ acts semisimply, so the computation takes place in the weight-zero subcomplex. These ingredients go back to Feigin and Fuchs~\cite{FF,Fu}; what is new is their implementation for $\osp(2|2)$: the structure of $\g_0$, the Koszul structure of $U(\n)$, and a charge argument showing $\Hr^p(\n,M)^{\t}=0$ for $p\ge2$.

Our main result is Theorem~\ref{thm:main}: $\mathrm{H}^n(\osp(2|2),\D^2_{\lambda,\mu})$ vanishes unless $\mu=\lambda$ or $(\lambda,\mu)=(-\frac k2,\frac k2)$ with $k\ge1$; its Poincar\'e polynomial is $(1+t)^2$ in the first case and $(1+t)^3$ in the second, all classes are even, and the cohomology is an exterior algebra on two generators for $\mu=\lambda$ and a free module of rank $2$ over it in the resonant case. In particular $\Hr^2$ and $\Hr^3$ are computed here for the first time. The bound $3=\dim\t+1$ is not the global dimension of $U(\n)$ (which is infinite, since the Koszul dual of $U(\n)$ is infinite-dimensional): the vanishing of $\Hr^p(\n,M)^{\t}$ for $p\ge2$ is specific to jet modules (Proposition~\ref{prop:n}). For $\sltwo$ and $\osp(1|2)$, $U(\n)$ is a polynomial algebra in one variable and the same method gives the bound $1+1=2$.

\medskip
Section~\ref{sec:def} recalls definitions and notation, Section~\ref{sec:results} states the main theorem, the explicit cocycles, the multiplicative structure and consistency checks for $\sltwo$ and $\osp(1|2)$, and Section~\ref{sec:proofs} contains the proofs.

\section{Definitions and notation}\label{sec:def}

Throughout, vector spaces are taken over $\C$, and $\g$ denotes the complexification of the real Lie superalgebra. This is harmless. For a real module $V_\R$ one has $C^\bullet(\g_\C,V_\C)=C^\bullet(\g,V_\R)\otimes_\R\C$, hence $\Hr^n(\g,V_\R)\otimes\C=\Hr^n(\g_\C,V_\C)$, and the dimensions agree. Moreover, the proof of Proposition~\ref{prop:comp} involves only Taylor jets at the origin and is valid verbatim over $\R$ and over $\C$; it reduces the smooth real case to the formal one with coefficients $\Dh_\R$, whose complexification is $\Dh_\C$. This justifies passing from smooth real to formal complex coefficients.

\subsection{Contact vector fields and \texorpdfstring{$\osp(2|2)$}{osp(2|2)}}

Let $C^\infty(\R^{1|2})$ consist of the functions $$F=f_0(x)+f_1(x)\theta_1+f_2(x)\theta_2+f_{12}(x)\theta_1\theta_2,$$ where $x$ is even variable and $\theta_1,\theta_2$ are the odd (satisfying $\theta_i\theta_j=-\theta_j\theta_i$). Put $\partial_i=\partial/\partial\theta_i$ and
$$
\eta_i=\partial_i+\theta_i\partial_x\quad\text{and}\quad\eb_i=\partial_i-\theta_i\partial_x,
$$
so that
$$
\partial_x=\eta_i^2\quad\text{and}\quad \partial_i=\eta_i-\theta_i \eta_i^2.
$$
The standard contact structure on the superspace $\mathbb{R}^{1|2}$ is given by the $1$-form
\begin{equation*}
\sigma_2=dx+\theta_1d\theta_1+\theta_2d\theta_2,
\end{equation*}
 and the Lie superalgebra $\K(2)$ of contact vector fields on $\R^{1|2}$  consists of the fields
\begin{equation}\label{eq:XF}
X_F=F\partial_x-\tfrac12(-1)^{|F|}\sum_{i=1}^2\eb_i(F)\,\eb_i,\qquad F\in C^\infty(\R^{1|2}),
\end{equation}
with $[X_F,X_G]=X_{\{F,G\}}$ and
\begin{equation}\label{eq:bracket}
\{F,G\}=FG'-F'G-\tfrac12(-1)^{|F|}\sum_{i=1}^2\eb_i(F)\,\eb_i(G),\qquad F'=\partial_xF,
\end{equation}
where $|F|\in\{0,1\}$ is the parity of $F$ (so that $X_F$ has the parity of $F$). The orthosymplectic superalgebra is
\[
\g:=\osp(2|2)=\mathrm{Span}\bigl(X_1,X_x,X_{x^2},X_{x\theta_1},X_{x\theta_2},X_{\theta_1},X_{\theta_2},X_{\theta_1\theta_2}\bigr),
\]
of dimension $(4|4)$. It contains $\osp(1|2)=\mathrm{Span}(X_1,X_x,X_{x^2},X_{x\theta_1},X_{\theta_1})$.

\subsection{Densities and differential operators}

The space of $\lambda$-densities is $$\F^2_\lambda=\{F\sigma_2^\lambda,~~F\in C^\infty(\R^{1|2})\}.$$ The Lie derivative along $X_G\in\K(2)$ is
\begin{equation}\label{eq:Lie}
\Lie^\lambda_{X_G}(F\sigma_2^\lambda)=\bigl(X_G(F)+\lambda G'F\bigr)\sigma_2^\lambda .
\end{equation}
The spaces $\Dlm^2$ of differential operators $A:\mathfrak{F}_{\lambda}\rightarrow \mathfrak{F}_\mu$ are $\mathcal{K}(2)$- and $\mathfrak{osp}(2|2)$-modules for the natural action:
\begin{equation}\label{eq:action}
X_F\cdot A=\Lie^\mu_{X_F}\circ A-(-1)^{|F||A|}A\circ\Lie^\lambda_{X_F} .
\end{equation}
where $|A|$ denotes the parity of the operator $A$. Due to the fact that $\partial_x=-\eb_i^2$ and $\eb_2\eb_1=-\eb_1\eb_2$, the superspace $\Dlm^2$ is
spanned, as a $C^\infty(\R^{1|2})$-module, by the operators $D^\alpha$,
$\alpha=(\alpha_1,\alpha_2,\alpha_3)\in\{0,1\}^2\times\N$, defined by
$$D^\alpha(F\sigma^\lambda_2)=\eb_1^{\alpha_1}\eb_2^{\alpha_2}\partial_x^{\alpha_3}(F)\,\sigma^\mu_2.$$

\medskip\noindent\textbf{Classes of operators.} Let $\mathcal O$ be the algebra of functions $F=f_0+f_1\theta_1+f_2\theta_2+f_{12}\theta_1\theta_2$ whose components are smooth, polynomial, or formal power series in $x$. A differential operator (of finite order) $A:\F_\lambda\to\F_\mu$, with coefficients in $\mathcal O,$ is a finite sum
\[
A=\sum f_\alpha\,D^\alpha,\quad  f_\alpha\in\mathcal O.
\]
We write $\D^{2}_{\lambda,\mu}$, $\Dp{}^{2}_{\lambda,\mu}$, $\Dh^{2}_{\lambda,\mu}$ for the smooth, polynomial and formal cases, with the action \eqref{eq:action}. Each of these spaces is filtered,
$$\D^{2,0}_{\lambda,\mu}\subset\D^{2,\frac12}_{\lambda,\mu}\subset\D^{2,1}_{\lambda,\mu}\subset
\D^{2,\frac32}_{\lambda,\mu}\subset\cdots\subset\D^{2,k}_{\lambda,\mu}\subset\cdots,$$ where
$$
\D^{2,k}_{\lambda,\mu}=\left\{\sum f_\alpha D^\alpha~:~|\alpha|:=\tfrac12(\alpha_1+\alpha_2)+\alpha_3\le k\right\}.
$$
For $N\in\N$ we define $\D^{(N)}=\D^{2,\tfrac N2}_{\lambda,\mu}$ which will be useful in the proofs in Section~\ref{sec:proofs}.
We also use $\Oh=\C[[x]]\otimes\Lambda(\theta_1,\theta_2)$, $\Fh_\lambda=\Oh\,\sigma_2^\lambda$, and the space $\Dc_{\lambda,\mu}$ of \emph{continuous} linear maps $\Fh_\lambda\to\Fh_\mu$ for the adic topology (each Taylor coefficient of the output depends on finitely many of the input). $\Dc_{\lambda,\mu}$ contains $\Dh^{2}_{\lambda,\mu}$, strictly (e.g.\ $F(x)\mapsto F(x^2)$). Proposition~\ref{prop:comp} shows that all these spaces have the same cohomology.

\subsection{Cohomology}
Let $\mathfrak{g}$ be a Lie superalgebra acting on a superspace $V$. For a homogeneous element $u$ we write $|u|$ for its parity. The space of $j$-cochains of $\mathfrak{g}$ with values in $V$ is the $\mathfrak{g}$-module
\begin{equation*}
C^j(\mathfrak{g}, V ) := \mathrm{Hom}(\Lambda^j(\mathfrak{g}),V)\quad\text{for}\quad j\geq1,\qquad C^0(\mathfrak{g}, V) =V,
\end{equation*}
where $\Lambda^j$ denotes the super exterior power. A homogeneous cochain $f\in C^j(\g,V)$ has parity $|f|=|f(u_1,\dots,u_j)|+|u_1|+\dots+|u_j|\pmod 2$ (parity of the value minus parity of the arguments), and a cochain with values in $V$ is \emph{even} if $|f|=0$.

For $j\geq0$ and a homogeneous $f\in C^j(\g,V)$, the \emph{coboundary operator} $\delta=\delta_j: C^j(\mathfrak{g}, V)\rightarrow C^{j+1}(\mathfrak{g}, V )$ is given, on homogeneous $u_0,\dots,u_j\in\g$, by
\begin{equation}\label{eq:cobord}
\begin{aligned}
(\delta f)(u_0,\dots,u_j)=&\sum_{i=0}^j(-1)^{\varphi_i}\, u_i\cdot f(u_0,\dots,\widehat{u_i},\dots,u_j)\\
&+ \sum_{0\leq i<i'\leq j}(-1)^{\varphi_{i,i'}}f([u_i,u_{i'}],u_0,\dots,\widehat{u_i},\dots,\widehat{u_{i'}},\dots, u_j),
\end{aligned}
\end{equation}
where the signs are
\[
\varphi_i=i+|u_i|\bigl(|f|+|u_0|+\cdots+|u_{i-1}|\bigr),
\]
\[
\varphi_{i,i'}=i+i'+|u_i|\bigl(|u_0|+\cdots+|u_{i-1}|\bigr)+|u_{i'}|\bigl(|u_0|+\cdots+\widehat{|u_i|}+\cdots+|u_{i'-1}|\bigr).
\]
Here $\widehat{\ \cdot\ }$ means omission. For $j=0$ and $f=v\in V$, formula \eqref{eq:cobord} contains only the first sum with $i=0$, and gives $$(\delta v)(u_0)=(-1)^{|u_0||v|}\,u_0\cdot v,\qquad u_0\in\g;$$ no separate definition is needed. These sign conventions are used throughout; the dimensions and ranks computed below do not depend on them, and wherever the explicit value of a cochain depends on a sign convention (Section~\ref{sec:proofs}, Koszul complex), that convention is fixed explicitly.

Since $\delta^2=0$, the kernel $Z^j(\mathfrak{g},V)$ of $\delta_j$ (the space of $j$-cocycles) contains the image $B^j(\mathfrak{g},V)$ of $\delta_{j-1}$ (the space of $j$-coboundaries). The $j^{th}$ cohomology space is the quotient
\begin{equation*}
\mathrm{H}^j(\mathfrak{g},V):=Z^j(\mathfrak{g},V)/B^j(\mathfrak{g},V).
\end{equation*}

\section{Results}\label{sec:results}

We begin by establishing some notation. Let
$$
\theta_\pm=\theta_1\pm i\theta_2,\quad Q_a=X_{x\theta_a},\quad Q_\pm=Q_1\pm iQ_2,\quad J=\Fh_\lambda,\quad z=X_{\theta_1\theta_2},\quad e=X_{x^2},
$$
$$
M=M_{\lambda,\mu}:=\Hom_{\mathrm{cont}}(J,\C_\mu),\quad \t=\mathrm{Span}(X_x,z),\quad \text{and} \quad\n=\mathrm{Span}(e,Q_+,Q_-).
$$
Throughout a pair $(\lambda,\mu)\in\C^2$ is said to be \emph{resonant} if $(\lambda,\mu)=(-\tfrac k2,\tfrac k2)$ with $k\in\N\setminus\{0\}$.
\subsection{The basic cochains}
Let $\kappa,\rho:\g\to\Oh$ be given by
\[
\kappa(X_G)=G',\qquad \rho(X_G)=\eb_1\eb_2(G);
\]
both are functions, regarded as multiplication operators. They are even $1$-cocycles with values in $\Oh$ (Lemma~\ref{lem:kr}), hence with values in $\D^{\,2}_{\lambda,\lambda}$ for every $\lambda$. For $k\ge1$ put
\[
A_k:=\eb_1\eb_2^{\,2k-1}\in\D^{\,2}_{\lambda,\lambda+k},
\]
an even operator, and define the $1$-cochain
\[
\overline\Upsilon_k(X_G)=(k-1)\,G''\,\eb_1\eb_2^{\,2k-3}+(-1)^{|G|}\bigl(\eb_2(G')\,\eb_1^{\,2k-1}-\eb_1(G')\,\eb_2^{\,2k-1}\bigr)
\]
(the first term is absent for $k=1$). By Lemma~\ref{lem:Ak}, $\overline\Upsilon_k$ is an even $1$-cocycle with values in $\D^{\,2}_{\lambda,\lambda+k}$, and $A_k$ is $\g$-invariant exactly when $(\lambda,\lambda+k)=(-\frac k2,\frac k2)$.

\noindent\textbf{Relation with \cite{BFBo}.} $\kappa=\Upsilon_{\lambda,\lambda}$, $\kappa A_k=\Upsilon_{-k/2,k/2}$, and for $\lambda=0$, $\rho=\widetilde\Upsilon_{0,0}$.

\subsection{Cup products}\label{sec:cup}
The space $\D^{\,2}_{\lambda,\mu}$ is a module over the superalgebra $\Oh$ of functions by $f\mapsto f\circ A$, and
$$X\cdot(f\circ A)=X(f)\circ A+(-1)^{|X||f|}f\circ(X\cdot A);$$
that is, the pairing $\Oh\otimes\D^{\,2}_{\lambda,\mu}\to\D^{\,2}_{\lambda,\mu}$ is an \emph{even $\g$-equivariant bilinear map}. The same holds for the multiplication $\Oh\otimes\Oh\to\Oh$. For an even $\g$-equivariant bilinear map $V\otimes W\to U$, the usual formula with Koszul signs (sum over $(p,q)$-shuffles) defines a cup product $C^p(\g,V)\otimes C^q(\g,W)\to C^{p+q}(\g,U)$; for even cochains $a,\Phi$ it satisfies
$$\delta(a\cup\Phi)=\delta a\cup\Phi+(-1)^pa\cup\delta\Phi.$$
Hence the cup product of cocycles is a cocycle, the cup product of a cocycle with a coboundary is a coboundary, and the product passes to cohomology. It is associative because $f\circ(g\circ A)=(fg)\circ A$, and graded commutative when the pairing is supercommutative (this is the case for $\Oh\otimes\Oh\to\Oh$). All the cochains used below are even, so the Koszul signs only involve the parities of the arguments. For an even cocycle $a\in Z^1(\g,\Oh)$ and a $1$-cochain $\Phi$,
\[
(a\cup\Phi)(X_G,X_H)=a(X_G)\circ\Phi(X_H)-(-1)^{|G||H|}a(X_H)\circ\Phi(X_G).
\]
In particular $\omega:=\kappa\cup\rho\in Z^2(\g,\Oh)$, with
\[
\omega(X_G,X_H)=G'\cdot\eb_1\eb_2(H)-(-1)^{|G||H|}H'\cdot\eb_1\eb_2(G).
\]
In degree $3$ we need, for an even $1$-cochain $\Phi$,
\[\aligned
(\omega\cup\Phi)(X_F,X_G,X_H)&=\omega(X_F,X_G)\Phi(X_H)+(-1)^{|F|(|G|+|H|)}\omega(X_G,X_H)\Phi(X_F)\\~~&+(-1)^{|H|(|F|+|G|)}\omega(X_H,X_F)\Phi(X_G),
\endaligned
\]
and we put $\kappa\cup\rho\cup\Phi:=\omega\cup\Phi$. Finally $\kappa\cup\kappa=\rho\cup\rho=0$ already at the cochain level: for instance $$(\kappa\cup\kappa)(X_G,X_H)=G'H'-(-1)^{|G||H|}H'G'=0,$$ because $G',\,H'$ have the parities of $G,\,H$ and supercommute (same argument for $\rho$).

\subsection{Main results}
\begin{theorem}\label{thm:main}
Let $(\lambda,\mu)\in\C^2$ and $\Hr^n=\Hr^n(\osp(2|2),\D^{\,2}_{\lambda,\mu})$.
\begin{enumerate}[label=\textup{(\arabic*)},leftmargin=*]
\item \emph{Dimensions.} If $\mu=\lambda$, $\dim\Hr^n=1,2,1$ for $n=0,1,2$ and $0$ for $n\ge3$. If $(\lambda,\mu)$ is resonant, $\dim\Hr^n=1,3,3,1$ for $n=0,1,2,3$ and $0$ for $n\ge4$. Otherwise $\Hr^n=0$ for all $n$.
\item \emph{Structure as vector spaces.} Every class is even, and
\[
\Hr^n\simeq\Lambda^n(\t^*)\otimes \Hr^0(\n,M)^{\t}\ \oplus\ \Lambda^{n-1}(\t^*)\otimes \Hr^1(\n,M)^{\t}.
\]
In particular, for $\mu=\lambda$, $\Hr^n\simeq\Lambda^n(\t^*)$.
\item \emph{Multiplicative structure.} If $\mu=\lambda$, then $\Hr^\bullet(\osp(2|2),\D^{\,2}_{\lambda,\lambda})\cong\Lambda(\kappa,\rho)$ as algebras for the cup product: the exterior algebra on the classes of $\kappa$ and $\rho$. If $(\lambda,\mu)=(-\frac k2,\frac k2)$ is resonant, $\Hr^\bullet$ is a free module of rank $2$ over $\Lambda(\kappa,\rho)$, with basis $[A_k]$ in degree $0$ and $[\overline\Upsilon_k]$ in degree $1$. Explicit bases in every degree are given in Proposition~\ref{prop:rep}.
\end{enumerate}
\end{theorem}

\begin{corollary}\label{cor:main}
\begin{enumerate}[label=\textup{(\alph*)},leftmargin=*]
\item For $n=1$ we recover the theorem of Ben Fraj and Boujelbene \cite[Theorem~3.1]{BFBo}: $\Hr^1$ has dimension $2$ if $\mu=\lambda$, $3$ if $(\lambda,\mu)$ is resonant, and $0$ otherwise.
\item The Poincar\'e polynomial $\sum_n\dim\Hr^n\,t^n$ equals $(1+t)^2$ if $\mu=\lambda$, $(1+t)^3$ if $(\lambda,\mu)$ is resonant, and $0$ otherwise. In particular $\Hr^n=0$ for $n\ge4$; $\Hr^2\neq0$ if and only if $\mu=\lambda$ or $(\lambda,\mu)$ is resonant (dimensions $1$ and $3$); $\Hr^3\ne0$ if and only if $(\lambda,\mu)$ is resonant (dimension $1$).
\end{enumerate}
\end{corollary}

\begin{remark}[Relation with deformations]\label{rem:deform}
In the Nijenhuis--Richardson theory~\cite{NR}, infinitesimal deformations of a $\g$-module $V$ are governed by $\Hr^1(\g,\mathrm{End}(V))$ and the obstructions by $\Hr^2$; see~\cite{AALO,BF,BFBo}. The groups $\Hr^2(\osp(2|2),\D^{\,2}_{\lambda,\mu})$ above are thus the natural receptacle for such obstructions; the deformation problem itself is not treated here.
\end{remark}

\begin{remark}\label{rem:scope}
By Proposition~\ref{prop:comp}, Theorem~\ref{thm:main} holds verbatim for differential operators with smooth, polynomial or formal coefficients, and also for continuous operators on formal jets. All the cocycles of Proposition~\ref{prop:rep} are differential operators with polynomial coefficients.
\end{remark}

\subsection{Consistency checks: $\sltwo$ and $\osp(1|2)$}
As a test of the method and of the sign conventions, we treat $\sltwo\subset\Vect(\R)$ acting on $\D_{\lambda,\mu}$ and $\osp(1|2)\subset\K(1)$ acting on $\D^{\,1}_{\lambda,\mu}$; the proofs carry over unchanged. Here $\dim\t=1$, so the cohomology vanishes above degree two, against the bound three for $\osp(2|2)$.

\begin{proposition}[Consistency checks]\label{prop:check}
\begin{enumerate}[label=\textup{(\alph*)},leftmargin=*]
\item \emph{$\sltwo$.} The Poincar\'e polynomial of $\Hr^\bullet(\sltwo,\D_{\lambda,\mu})$ is $1+t$ if $\mu=\lambda$; $(1+t)^2$ if $(\lambda,\mu)=(\frac{1-k}2,\frac{1+k}2)$ with $k\in\N\setminus\{0\}$; and $0$ otherwise. In the resonant case $\Hr^0=\C\,\partial_x^{\,k}$ (the Bol operator), and $\Hr^1$ has basis $\kappa\,\partial_x^{\,k}$ and $X_G\mapsto G''\partial_x^{\,k-1}$, where $$X_G\cdot\partial_x^{\,k}=-\tfrac k2(2\lambda+k-1)\,G''\,\partial_x^{\,k-1}.$$
\item \emph{$\osp(1|2)$.} The Poincar\'e polynomial of $\Hr^\bullet(\osp(1|2),\D^{\,1}_{\lambda,\mu})$ is $1+t$ if $\mu=\lambda$; $(1+t)^2$ if $(\lambda,\mu)=(\frac{1-k}2,\frac k2)$ with $k\in\N\setminus\{0\}$; and $0$ otherwise. In the resonant case the classes in $\Hr^0$ and $\Hr^1$ are odd, $\Hr^0$ is spanned by the odd invariant operator of order $k-\frac12$ (the super-Bol operator $\eb^{\,2k-1}$), and $\Hr^1$ is two-dimensional.
\end{enumerate}
\end{proposition}
Part~(a) recovers the Bol operators of $\sltwo$ and is consistent with~\cite{Lec}; part~(b) gives the resonant values $(\frac{1-k}2,\frac k2)$ and the two classes of $\Hr^1$ found in~\cite{BBA} (see also~\cite[Section~4.2]{BFBo}).

\section{Proofs}\label{sec:proofs}

\subsection{The isotropy superalgebra, the jet module and frame commutators}

Let $\g_0\subset\g$ be the subalgebra of fields vanishing at the origin $(x,\theta_1,\theta_2)=(0,0,0)$. Let $\theta_\pm=\theta_1\pm i\theta_2$ and define the basis of $\Oh$
\[
a_n=x^n,\qquad b_n^\pm=x^n\theta_\pm,\qquad c_n=x^n\theta_+\theta_-\qquad(n\ge0).
\]
Put $\nu_n=\tfrac n2+\lambda$.

\begin{lemma}\label{lem:g0}
(i) $\g_0=\mathrm{Span}(X_x,z,e,Q_1,Q_2)$, it has dimension $(3|2)$ and codimension $(1|2)$.

(ii)  $\g_0=\t\ltimes\n$ and
\[
[Q_+,Q_+]=[Q_-,Q_-]=0,\quad [Q_+,Q_-]=e,\quad [e,\n]=0,
\]
\[
[X_x,e]=e,\quad [X_x,Q_\pm]=\tfrac12Q_\pm,\quad [z,e]=0,\quad [z,Q_\pm]=\pm\tfrac i2Q_\pm .
\]

(iii) Define the charge $q$ on $\t$-weight vectors by $q=-2i\times(\text{eigenvalue of }z)$. Then $$(X_x\text{-weight},q)=(1,0)\quad\text{for}\quad e\quad\text{and}\quad (\tfrac12,\pm1)\quad\text{for}\quad Q_\pm.$$

(iv) On $J=\Fh_\lambda$, with the convention that omitted products vanish, we have:
\begin{itemize}[leftmargin=*]
\item [1.] $X_xa_n=(n+\lambda)a_n$, $~~X_xb_n^\pm=(n+\frac12+\lambda)b_n^\pm$, $~~X_xc_n=(n+1+\lambda)c_n$; \\the charge $q$ is $0,\pm1,0$ on $a_n,b_n^\pm,c_n$ respectively;
\item [2.] $Q_+a_n=\nu_nb_n^+$, $\quad Q_-a_n=\nu_nb_n^-$;
\item [3.] $Q_+b_n^+=0=Q_-b_n^-$;
\item [4.] $Q_+b_n^-=a_{n+1}+\nu_{n+1}c_n$, $\quad Q_-b_n^+=a_{n+1}-\nu_{n+1}c_n$;
\item [5.] $Q_+c_n=-b_{n+1}^+$, $\quad Q_-c_n=b_{n+1}^-$.
\end{itemize}

(v) For every $G\in\g$ and $i=1,2$, the (super)commutator satisfies
\[
[X_G,\eb_i]=\tfrac12\sum_j(\eb_i\eb_jG)\,\eb_j .
\]
\end{lemma}

\begin{proof}
 (i)--(iii). By \eqref{eq:XF}, the coefficients of $X_F$ at the origin are $F(0)$ for $\partial_x$ and, for $\partial_i$, a multiple of $\eb_i(F)(0)$. Among the eight basis elements, $X_1,X_{\theta_1},X_{\theta_2}$ do not vanish at the origin, whereas $X_x,X_{x^2},X_{x\theta_a}$ and $X_{\theta_1\theta_2}$ do (for $X_{\theta_1\theta_2}$: $\eb_1(\theta_1\theta_2)=\theta_2$ and $\eb_2(\theta_1\theta_2)=-\theta_1$). This proves (i).

For the brackets we use \eqref{eq:bracket} with $$\eb_1(x\theta_1)=x,\quad \eb_2(x\theta_1)=\theta_1\theta_2,\quad \eb_1(x\theta_2)=-\theta_1\theta_2,\quad \eb_2(x\theta_2)=x.$$ For $F=G=x\theta_1$ the first two terms of \eqref{eq:bracket} vanish ($\theta_1^2=0$), and $-\frac12(-1)^{|F|}=\frac12$ gives $$
\{x\theta_1,x\theta_1\}=\tfrac12\bigl(x^2+(\theta_1\theta_2)^2\bigr)=\tfrac12x^2.
$$
 Similarly $$\{x\theta_2,x\theta_2\}=\frac12x^2,$$ and for $F=x\theta_1$, $G=x\theta_2$ the sum $$\sum\eb_i(F)\eb_i(G)=x(-\theta_1\theta_2)+\theta_1\theta_2x=0,$$ so $\{x\theta_1,x\theta_2\}=0$. Thus $$[Q_1,Q_1]=[Q_2,Q_2]=\frac12e\quad\text{and}\quad [Q_1,Q_2]=0,$$ whence $$[Q_+,Q_+]=\frac12e-\frac12e+2i[Q_1,Q_2]=0\quad\text{and}\quad [Q_+,Q_-]=[Q_1,Q_1]+[Q_2,Q_2]=e.$$

Centrality of $e$: $$\{x^2,x\theta_a\}=x^2\theta_a-2x\cdot x\theta_a+x^2\theta_a=0$$ (the last term comes from $\sum\eb_i(x^2)\eb_i(x\theta_a)=-2x^2\theta_a$). The brackets with $X_x$ follow from $$\{x,F\}=(n+\tfrac{|\theta|}2-1)F$$ for $F$ of $x$-degree $n$ and $\theta$-degree $|\theta|$. For $z$: $$\{\theta_1\theta_2,x\theta_1\}=-\frac12x\theta_2\quad\text{and}\quad\{\theta_1\theta_2,x\theta_2\}=\frac12x\theta_1,$$ i.e.\ $$[z,Q_1]=-\frac12Q_2\quad\text{and}\quad [z,Q_2]=\frac12Q_1,$$ so $$[z,Q_\pm]=\pm\frac i2Q_\pm.$$

(iv). By \eqref{eq:XF} and \eqref{eq:Lie}, $Q_1=X_{x\theta_1}$ acts by $$Q_1F=x\theta_1F'+\frac12\bigl(x\eb_1(F)+\theta_1\theta_2\eb_2(F)\bigr)+\lambda\theta_1F,$$ and $Q_2=X_{x\theta_2}$ by $$Q_2F=x\theta_2F'+\frac12\bigl(-\theta_1\theta_2\eb_1(F)+x\eb_2(F)\bigr)+\lambda\theta_2F.$$ A direct evaluation on the monomials $x^n$, $x^n\theta_a$ and $x^n\theta_1\theta_2$ gives
\begin{align*}
&Q_ax^n=\nu_nx^n\theta_a;\\
&Q_1(x^n\theta_1)=\tfrac12x^{n+1},\quad Q_1(x^n\theta_2)=\nu_{n+1}x^n\theta_1\theta_2,\\
&Q_2(x^n\theta_1)=-\nu_{n+1}x^n\theta_1\theta_2,\quad Q_2(x^n\theta_2)=\tfrac12x^{n+1};\\
&Q_1(x^n\theta_1\theta_2)=\tfrac12x^{n+1}\theta_2,\quad Q_2(x^n\theta_1\theta_2)=-\tfrac12x^{n+1}\theta_1.
\end{align*}
For instance $$Q_1x^n=nx^n\theta_1-\tfrac n2x^n\theta_1+\lambda x^n\theta_1\quad\text{and}\quad Q_1(x^n\theta_2)=nx^n\theta_1\theta_2+\tfrac{1-n}2x^n\theta_1\theta_2+\lambda x^n\theta_1\theta_2.$$ The stated formulas follow by taking the combinations $$Q_\pm=Q_1\pm iQ_2$$ and using $$\theta_+\theta_-=-2i\theta_1\theta_2.$$ The weights come from $X_xF=(n+\tfrac{|\theta|}2)F$ plus $\lambda F$, and $z\theta_\pm=\pm\frac i2\theta_\pm$.\\

(v). Both sides are linear in $G$, so it suffices to check the eight basis elements. For $X_1$ and $X_{\theta_a}$ both sides vanish (translations commute with $\eb_i$, and $\eb_i\eb_jG=0$). For $X_x=x\partial_x+\frac12\sum\theta_j\partial_j$ one finds $$[X_x,\eb_i]=-\frac12\eb_i,\quad\text{and}\quad \eb_i\eb_jx=-\delta_{ij}.$$ For $X_{x^2}=x^2\partial_x+x\sum\theta_j\partial_j$ both sides equal $-x\eb_i+\theta_i\sum_j\theta_j\partial_j$. For $z=X_{\theta_1\theta_2}$: $$[z,\eb_1]=-\frac12\eb_2\quad\text{and}\quad [z,\eb_2]=\frac12\eb_1,$$ while $\eb_1\eb_2(\theta_1\theta_2)=-1$. For $X_{x\theta_1}$: $$[X_{x\theta_1},\eb_1]=\frac12(-\theta_1\eb_1+\theta_2\eb_2)\quad\text{and}\quad [X_{x\theta_1},\eb_2]=-\frac12(\theta_2\eb_1+\theta_1\eb_2),$$ in agreement with the right-hand side; $X_{x\theta_2}$ follows by exchanging the indices $1$ and $2$.
\end{proof}

\subsection{Reduction to the isotropy superalgebra}

Let $\C_\mu$ be the one-dimensional $\g_0$-module on which $X_x$ acts by $\mu$ and $z,\,e,\,Q_\pm$ act by $0$ (this is the fibre at the origin of $\Fh_\mu$: $\Lie^\mu_{X_G}(1)=\mu G'$, and $G'=1$ for $G=x$, $G'(0)=0$ for the other generators of $\g_0$). Let $J=\Fh_\lambda$ regarded as a $\g_0$-module (the jets of $\lambda$-densities at the origin), and
\[
M=M_{\lambda,\mu}:=\Hom_{\mathrm{cont}}(J,\C_\mu),\qquad (X\cdot\varphi)(F)=X\cdot\varphi(F)-(-1)^{X\varphi}\varphi(X\cdot F).
\]

\begin{proposition}[Reduction]\label{prop:comp}
For all $n$ and all $(\lambda,\mu)$,
\[
\Hr^n(\g,\D^{\,2}_{\lambda,\mu})\simeq \Hr^n(\g,\Dp{}^{\,2}_{\lambda,\mu})\simeq \Hr^n(\g,\Dh^{\,2}_{\lambda,\mu})\simeq \Hr^n(\g,\Dc{}^{\,2}_{\lambda,\mu})\simeq \Hr^n(\g_0,M_{\lambda,\mu}),
\]
the isomorphisms being induced by restriction to $\g_0$ and $A\mapsto\ev(A)$.
\end{proposition}

\begin{proof}
\emph{The case of $\Dc$ (Eckmann--Shapiro).} We show $\Hr^n(\g,\Dc{}^{\,2}_{\lambda,\mu})\simeq \Hr^n(\g_0,M_{\lambda,\mu})$, the isomorphism being restriction to $\g_0$ followed by evaluation at the origin.

\emph{Step 0 (equivariance of the evaluation).} Let $$\ev_0:\Fh_\mu\to\C_\mu, ~~G\mapsto G(0).$$ For $X_F\in\g_0$ all coefficients of $X_F$ vanish at the origin, so $(X_FG)(0)=0$, and the density term gives $\mu F'(0)G(0)$, where $F'(0)=1$ for $F=x$ and $F'(0)=0$ for $F=x^2,\,x\theta_a,\,\theta_1\theta_2$. Hence $$\ev_0(\Lie^\mu_XG)=X\cdot\ev_0(G)\quad\text{for} X\in\g_0,$$ that is, the evaluation $\ev_0$ is $\g_0$-equivariant.

\emph{Step 1 ($\Dc{}^{\,2}_{\lambda,\mu}\simeq\Coind M$).} Here $\Coind N=\Hom_{U\g_0}(U\g,N)$ for a $\g_0$-module $N$, with $\g$ acting by right multiplication on $U\g$. For $A\in\Dc{}^{\,2}_{\lambda,\mu}$ and $u\in U\g$ put $$\Psi(A)(u):=\ev_0\circ(u\cdot A),$$ where $u\cdot A$ is the action \eqref{eq:action} extended to $U\g$. This is a continuous functional on $\Fh_\lambda$, so $\Psi(A)(u)\in M$. By Step~0, $$\Psi(A)(Xu)=X\cdot\Psi(A)(u)\quad\text{for}\quad X\in\g_0,$$ so $\Psi(A)\in\Coind M$; and $$\Psi(A)(uX)=\Psi(X\cdot A)(u),$$ so $\Psi$ is $\g$-equivariant. It is bijective, as we now show.

\emph{PBW basis.} The subspace $\p'=\langle X_1,X_{\theta_1},X_{\theta_2}\rangle$ is a subalgebra ($[X_{\theta_1},X_{\theta_2}]=0$ and $[X_{\theta_a},X_{\theta_a}]=\frac12X_1$, hence $X_{\theta_a}^2=\frac14X_1$), and $\g=\g_0\oplus\p'$. By the PBW theorem, $U\g$ is a free left $U\g_0$-module with basis the ordered monomials $$s_{jab}=X_1^{\,j}X_{\theta_1}^{\,a}X_{\theta_2}^{\,b},\qquad j\ge0,\ a,b\in\{0,1\}:$$ an odd generator occurs at most once in a PBW basis, and powers of $X_{\theta_a}$ are rewritten through $X_1$. We call $\ell(s_{jab})=2j+a+b$ the length of $s_{jab}$. A $U\g_0$-linear map $U\g\to M$ is thus the same as an arbitrary family $(\varphi_s)_s\in\prod_sM$.

\emph{Triangularity.} For $A\in\Dc{}^{\,2}_{\lambda,\mu}$ and $u\in U\g$ set $\psi_A(u)(F)=\ev_0\bigl(u(AF)\bigr)$, where $u$ acts on $\Fh_\mu$ by Lie derivatives; $\psi_A(u)\in M$. Since $u\cdot A=\sum u_{(1)}\circ A\circ S(u_{(2)})$, $$\Psi(A)(u)=\sum\pm\,\psi_A(u_{(1)})\circ S(u_{(2)}).$$ For $u=s=s_{jab}$, the terms with $u_{(2)}\ne1$ involve $u_{(1)}$ of strictly smaller length. Write such a $u_{(1)}=\sum u_0s'$ with $u_0\in U\g_0$ and $s'$ of length $\le\ell(u_{(1)})<\ell(s)$. By Step~0, $\ev_0(u_0G)=\chi(u_0)\ev_0(G)$, where $\chi:U\g_0\to\C$ is the character of $\C_\mu$, so $\psi_A(u_0s')=\chi(u_0)\psi_A(s')$. Therefore
\[
\Psi(A)(s)=\psi_A(s)+L_s\bigl((\psi_A(s'))_{\ell(s')<\ell(s)}\bigr),
\]
with $L_s$ linear and continuous. By induction on the length, $(\psi_A(s))_s\leftrightarrow(\Psi(A)(s))_s$ is a bijection of $\prod_sM$.

\emph{From $(\psi_A(s))_s$ to $A$.} Since $X_1=\partial_x$ and $X_{\theta_a}=\frac12(\partial_a+\theta_a\partial_x)$, and since the terms containing $\theta_a$ vanish at the origin, $$\ev_0\bigl(s_{jab}G\bigr)=\gamma_{jab}\,\tau_{jab}(G),\qquad \gamma_{jab}\neq0,$$ where $\tau_{jab}(G)$ is the Taylor coefficient of $x^j\theta_1^a\theta_2^b$ in $G$. Hence $\psi_A(s_{jab})=\gamma_{jab}\,\tau_{jab}\circ A$. A continuous linear map $A:\Fh_\lambda\to\Fh_\mu$ is exactly a family of continuous functionals $F\mapsto\tau_{jab}(AF)$, one for each $(j,a,b)$, that is, an element of $\prod_{jab}M$. So $A\mapsto(\psi_A(s))_s$ is a bijection onto $\prod_sM$. Composing with the previous bijection, $\Psi$ is bijective (injectivity: $A$ is determined by $\Psi(A)$; surjectivity: every family $(\varphi_s)$ comes from a continuous $A$).

\emph{Step 2 (Eckmann--Shapiro).} Since $U\g$ is a free $U\g_0$-module (PBW), $\Coind$ is exact and right adjoint to restriction: $$\Hom_{U\g}(P,\Coind M)\simeq\Hom_{U\g_0}(P,M).$$ Take a projective resolution $P_\bullet\to\C$ over $U\g$; each $P_i$ is also projective over $U\g_0$, so the two sides compute $\Ext_{U\g}(\C,\Coind M)=H^\bullet(\g,\Coind M)$ and $\Ext_{U\g_0}(\C,M)=H^\bullet(\g_0,M)$ respectively (the Chevalley--Eilenberg complex of a finite-dimensional Lie superalgebra computes $\Ext$ over its enveloping algebra). The same argument applies to any $\g_0$-module $N$ instead of $M$. The resulting isomorphism is restriction to $\g_0$ followed by evaluation at $1\in U\g$, which under $\Psi$ is $\ev_0$.

\emph{Step 3 (order filtration).} The subspaces $\D^{(N)}$, $\Dp{}^{(N)}$, $\Dh^{(N)}$ are $\g$-submodules. Indeed, for $X=X_G$ and $A$ of order filtration $\le N$, $$X\cdot A=[X_G,A]+\mu G'A-(-1)^{|G||A|}\lambda\,A\circ G'.$$ The last two terms are in $\D^{(N)}$ by Leibniz. For $A=f\,\partial_x^j\eb_1^a\eb_2^b$, $$[X_G,A]=X_G(f)\,\partial_x^j\eb_1^a\eb_2^b\pm f[X_G,\partial_x^j\eb_1^a\eb_2^b]$$ and, by Lemma~\ref{lem:g0}(v), $$[X_G,\eb_i]=\frac12\sum_j(\eb_i\eb_jG)\,\eb_j$$ and $[X_G,\partial_x]=-[X_G,\eb_1^2]$: each commutation replaces one $\eb$ by another $\eb$ times a function, and reordering with $\eb_i^2=-\partial_x$, $\eb_1\eb_2=-\eb_2\eb_1$ only produces terms of degree $\le N$.

Recall $J=\Fh_\lambda$ with basis $a_n,b^\pm_n,c_n$ of Lemma~\ref{lem:g0}(iv). Give them the degrees $2n$, $2n+1$, $2n+2$ (this is $2(\text{weight}-\lambda)$) and let $J^{(N)}$ be the span of the basis vectors of degree $>N$ (closed). By Lemma~\ref{lem:g0}(iv) every element of $\g_0$ preserves or raises the degree, so $J^{(N)}$ is a $\g_0$-submodule. Put
\[
M_{(N)}=\{\varphi\in M:\ \varphi|_{J^{(N)}}=0\}\ \text{(finite-dimensional $\g_0$-submodule)},\qquad M=\bigcup_NM_{(N)},
\]
the last equality because a continuous functional depends on finitely many Taylor coefficients.

\emph{Step 4 ($\Dh^{(N)}$ and $\Coind M_{(N)}$).} The map $\Psi$ of Step~1 restricts to a $\g$-equivariant bijection $$\Dh^{(N)}\to\Coind M_{(N)}.$$ For $D_{jab}=\partial_x^j\eb_1^a\eb_2^b$, the functional $$e_{jab}=\ev\circ D_{jab}:F\mapsto(D_{jab}F)(0)$$ is a nonzero multiple of the Taylor coefficient of $a_j$, $b_j^{\pm}$ (combinations) or $c_j$ according to $a+b=0,1,2$, so the $e_{jab}$ with $2j+a+b\le N$ form a basis of $M_{(N)}$. If $A\in\Dh^{(N)}$, then $u\cdot A\in\Dh^{(N)}$ (Step~3) and $$\ev_0\circ(u\cdot A)=\sum f_{jab}(0)\,e_{jab}\in M_{(N)};$$ so $\Psi(A)\in\Coind M_{(N)}$. $\Psi$ is injective (Step~1). For surjectivity, for an ordered monomial $s$ in $X_1,X_{\theta_a}$ one has, as in Step~1,
\[
\Psi(A)(s)=\sum_{j,a,b}(s_*f_{jab})(0)\,e_{jab}+(\text{terms with shorter }s'),
\]
where $s_*$ is the corresponding product of the derivations $\partial_x$, $\frac12(\partial_a+\theta_a\partial_x)$, and the shorter terms lie in $M_{(N)}$ by stability. The map $f\mapsto((s_*f)(0))_s$ is a bijection from $\Oh$ onto $\prod_s\C$ (it lists the Taylor coefficients of $f$, four for each power of $x$, indexed by $s_{jab}$). Hence the system, which is triangular for the length of $s$ as in Step~1, can be solved by induction on $\ell(s)$ for any family of coefficients $(f_{jab})_{2j+a+b\le N}$ prescribing $(\varphi_s)\in\prod_sM_{(N)}$: every family is reached.

\emph{Why two separate arguments.} The module $U\g$ is not finitely generated over $U\g_0$ (the $s_{jab}$ are infinitely many), so $\Coind=\Hom_{U\g_0}(U\g,-)\simeq\prod_s(-)$ does not commute with directed unions. Accordingly $\bigcup_N\Coind M_{(N)}\simeq\Dh$ is strictly smaller than $\Coind M\simeq\Dc$, where $M=\bigcup_NM_{(N)}$ (as the example $F(x)\mapsto F(x^2)$ shows). The two cases are therefore treated separately: $\Dc$ by Step~2 applied directly to the module $M$; $\Dh$ by Step~2 applied to each finite-dimensional $M_{(N)}$, followed by a limit. The limit is legitimate because $\Hr^n(\g,-)$ and $\Hr^n(\g_0,-)$ commute with directed unions ($\g$ and $\g_0$ are finite-dimensional, so the cochain spaces $\Hom(\Lambda^n\g,-)$ do). Both routes end at $\Hr^n(\g_0,M)$.

\emph{Formal.} Cochains of a finite-dimensional Lie superalgebra commute with directed unions, so $$\Hr^n(\g,\Dh)=\varinjlim_N\Hr^n(\g,\Dh^{(N)}).$$ By Step~4 and Step~2 above (valid for the finite-dimensional module $M_{(N)}$), $$\Hr^n(\g,\Dh^{(N)})\simeq \Hr^n(\g_0,M_{(N)}),$$ compatibly with inclusions, and $$\varinjlim_N\Hr^n(\g_0,M_{(N)})=\Hr^n(\g_0,M).$$ The case of $\Dc$ was treated above.

\emph{Polynomial.} $\mathrm{ad}\,X_x$ has finite-dimensional eigenspaces $V_w$ on $\Dh^{(N)}$ (for fixed $N$ and $w$ only finitely many $(j,a,b,\theta\text{-monomial})$ occur, and the power of $x$ is determined); $$\Dp{}^{(N)}=\bigoplus_wV_w\quad\text{and}\quad \Dh^{(N)}=\prod_wV_w.$$ The complex $C(\g,\cdot)$ splits according to the eigenvalue $c$ of $L_{X_x}$ (finite-dimensional pieces, as $\mathrm{ad}\,X_x$ is semisimple on $\g$), as a direct sum or a product respectively. By Cartan's formula $L_{X_x}=d\,i_{X_x}+i_{X_x}d$, and $i_{X_x}$ commutes with $L_{X_x}$, so every piece with $c\neq0$ is acyclic. The $c=0$ pieces coincide in the two cases. Hence $$\Hr^n(\g,\Dp{}^{(N)})\simeq \Hr^n(\g,\Dh^{(N)});$$ take the union over $N$.

\emph{Smooth.} The Taylor map $T:\D^{(N)}\to\Dh^{(N)}$ at $0$ is $\g$-equivariant (the vector fields are polynomial) and surjective (Borel). Its kernel $K^{(N)}$ consists of operators whose coefficients are flat at $x=0$. The element $X_1$ acts on $K^{(N)}$ by $\partial_x$ on the coefficients, which is bijective on flat functions ($F\mapsto\int_0^xF$ is the inverse). On $$C^n(\g,K^{(N)})=K^{(N)}\otimes\Lambda^n\g^*$$ the operator $$L_{X_1}=\rho(X_1)\otimes1+1\otimes\mathrm{ad}^*X_1$$ is a bijection plus a commuting nilpotent operator, hence bijective, and commutes with $d$; but $$L_{X_1}=d\,i_{X_1}+i_{X_1}d$$ acts by $0$ on cohomology. So $\Hr^\bullet(\g,K^{(N)})=0$, and the long exact sequence gives $$\Hr^n(\g,\D^{(N)})\simeq \Hr^n(\g,\Dh^{(N)}).$$ Take the union over $N$.
\end{proof}

\subsection{Cohomology of the isotropy superalgebra}

\begin{proposition}\label{prop:n}
(i) For every $n$, $\Hr^n(\g_0,M)\simeq\bigoplus_{a=0}^{2}\Lambda^a(\t^*)\otimes \Hr^{n-a}(\n,M)^{\t}$.

(ii) Put $\Delta=\mu-\lambda$. Then
\begin{itemize}[leftmargin=*]
\item [1.] $\Hr^p(\n,M)^\t=0$ for $p\ge2$;
\item [2.] $\Hr^0(\n,M)^\t$ has dimension $1$ if $\Delta=0$ or if $(\lambda,\mu)$ is resonant, and $0$ otherwise;
\item [3.] $\Hr^1(\n,M)^\t$ has dimension $1$ if $(\lambda,\mu)$ is resonant, and $0$ otherwise.
\end{itemize}
\end{proposition}

\begin{proof}
\emph{Step 1 (splitting off the torus).} Since $\g_0=\t\ltimes\n$ with $\t$ an abelian subalgebra, the cochain complex is $$C^\bullet(\g_0,M)=\Lambda^\bullet(\t^*)\otimes C^\bullet(\n,M)$$ with differential $d=d_{\n}\pm\sum_it_i^*\wedge L_{t_i}$, where $L_t$ is the natural action of $\t$ on $C^\bullet(\n,M)$ and $t_1,t_2$ is a basis of $\t$. The module $M$ is a direct sum of finite-dimensional $\t$-weight spaces, hence so is $C^\bullet(\n,M)$, and $\t$ acts semisimply on it. On the weight-$w$ part of $C(\g_0,M)$, $w\ne0$, choose $t\in\t$ with $w(t)\neq0$: Cartan's formula $$L_t=d\,i_t+i_t\,d$$ in the complex $C(\g_0,M)$ shows that $w(t)\,\mathrm{id}$ is null-homotopic, so that part is acyclic. ($d$ commutes with $L_t$, hence with the projection onto weight zero.) The $\t$-invariant subcomplex has $L_t=0$, hence differential $1\otimes d_\n$. Taking invariants is exact, so $$H^n(\g_0,M)=\bigoplus_a\Lambda^a(\t^*)\otimes H^{n-a}(\n,M)^{\t}.$$

\emph{Step 2 (Koszul resolution for $\n$).} The enveloping algebra $U=U(\n)$ is the quadratic algebra $$\C\langle Q_+,Q_-\rangle/(Q_+^2,Q_-^2),$$ with $e=Q_+Q_-+Q_-Q_+$ (central). It is Koszul, with Koszul dual $$U^!=\C\langle\xi_+,\xi_-\rangle/(\xi_+\xi_-,\xi_-\xi_+),$$ which has basis $\{1,\xi_+^k,\xi_-^k:k\ge1\}$.

By Lemma~\ref{lem:g0}, $$e=[Q_+,Q_-]=Q_+Q_-+Q_-Q_+\quad\text{and}\quad Q_\pm^2=\frac12[Q_\pm,Q_\pm]=0,$$ so $U$ is generated by $Q_\pm$. Centrality of $e$ is automatic: $$[e,Q_+]=Q_+Q_-Q_++Q_-Q_+^2-Q_+^2Q_--Q_+Q_-Q_+=0.$$ The PBW basis $e^m\{1,Q_+,Q_-,Q_+Q_-\}$ of $U(\n)$ has Hilbert series $$(1+t)^2/(1-t^2)=(1+t)/(1-t),$$ equal to that of the alternating words in $Q_+,Q_-$, so $U$ has no further relations. A quadratic monomial algebra is Koszul (\cite{Pri,PP}); the orthogonal of the relation space $\{Q_+^2,Q_-^2\}$ in $W\otimes W$ ($W=\mathrm{Span}(Q_+,Q_-)$) is $\mathrm{Span}\{Q_+Q_-,Q_-Q_+\}$, giving the stated $U^!$. Note that $U^!$ is infinite-dimensional, so $\Ext^p_U(\C,\C)\neq0$ for every $p$ and $U(\n)$ has infinite global dimension; the vanishing of $H^p(\n,M)^{\t}$ for $p\ge2$ below is a consequence of charge considerations, not of the homological dimension of $U(\n)$.

Consequently $$\Ext^p_U(\C,M)\simeq\Hom(\Tor^U_p(\C,J),\C_\mu)$$ (graded duality; here $J$ stands for the weight-graded module $\bigoplus_wJ_w$, which has finite-dimensional weight spaces and whose graded dual is $M$), and $\Tor^U_\bullet(\C,J)$ is the homology of the Koszul complex $$K_p=J\,u_+^{(p)}\oplus J\,u_-^{(p)}\quad (p\ge1),\quad K_0=J,\quad\text{with}\quad d\bigl(m\,u_\pm^{(p)}\bigr)=(Q_\pm m)\,u_\pm^{(p-1)}.$$ The generator $u_\pm^{(p)}$ has weight $(p/2;\pm p)$ for $(X_x;q)$.

\emph{Conventions.} We set $u_\pm^{(0)}=1$, so $K_0=J$, and we regard $u_\pm^{(p)}$ as a formal generator of parity $p\bmod2$: the element $m\,u_\pm^{(p)}$ has parity $|m|+p$, and $d$ is even. Then $d^2(m\,u^{(p)}_\pm)=(Q_\pm^2m)\,u^{(p-2)}_\pm=0$, because $Q_\pm^2=0$; no sign enters. The duality between $\Ext^p_U(\C,M)$ and $\Tor_p^U(\C,J)$ is fixed, for $p\le1$, by the following rule: a cochain $c\in C^p(\n,M)$ corresponds to the functional $\varphi$ on $K_p$ given by $$\varphi(m\,u_\pm^{(p)})=c(Q_\pm,\dots,Q_\pm)(m)\qquad(p\text{ arguments}),$$ so that $\varphi$ on $K_0=J$ is simply $c\in M$. Another choice would multiply $\varphi$ by a sign depending on $p$ and on the parity of $m$. This changes neither dimensions nor ranks, nor the vanishing statements below; it only affects the signs of the explicit values of $\varphi$ in the proof of Proposition~\ref{prop:rep}(b), which are computed with this rule.

\emph{Step 3 (computation of $\Hr^\bullet(\n,M)^\t$).} By the preceding discussion, $\Hr^p(\n,M)^\t$ is dual to the subspace of weight $(\mu;0)$ of $\Hr_p(K)$.

Charges: elements of $J$ have charge in $\{0,\pm1\}$, so an element $m\,u_\pm^{(p)}$ has charge $\mathrm{ch}(m)\pm p$, which is nonzero for $p\ge2$. Hence $K_p$ has no component of weight $(\mu;0)$ for $p\ge2$, which gives the first claim and shows that $H_1$ is the kernel of $d:K_1\to K_0$ in this weight, with no boundaries.

Weight $(\mu;0)$ in $K_0=J$: spanned by $a_\Delta$ (if $\Delta\in\N$) and $c_{\Delta-1}$ (if $\Delta\in\N\setminus\{0\}$).

Weight $(\mu;0)$ in $K_1$: the vectors of charge $-1$ (resp.\ $+1$) paired with $u_+$ (resp.\ $u_-$) are $b_m^-u_+$ and $b_m^+u_-$, of weight $(m+1+\lambda;0)$; so they occur when $m=\Delta-1\ge0$. By Lemma~\ref{lem:g0}(iv),
\[
d\bigl(\alpha\,b_m^-u_++\beta\,b_m^+u_-\bigr)=(\alpha+\beta)\,a_{m+1}+(\alpha-\beta)\,\nu_{m+1}\,c_m .
\]
If $\Delta\notin\N$, both spaces are zero. If $\Delta=0$, $K_1=0$ and $K_0=\C a_0$, so $\Hr_0$ has dimension $1$ and $\Hr_1=0$. If $\Delta=k\in\N\setminus\{0\}$, the map $d:\C^2\to\C^2$ has matrix $\begin{pmatrix}1&1\\ \nu_k&-\nu_k\end{pmatrix}$, of rank $2$ if $\nu_k=k/2+\lambda\ne0$ and of rank $1$ if $\nu_k=0$, that is if $\lambda=-k/2$ and $\mu=k/2$. In the latter case $\dim \Hr_0=\dim \Hr_1=1$ (the image is $\C a_k$ and $H_1$ is spanned by $b^-_{k-1}u_+-b^+_{k-1}u_-$); otherwise both vanish.
\end{proof}

\subsection{Proof of Theorem~\ref{thm:main}}

By Proposition~\ref{prop:comp} and Proposition~\ref{prop:n}, with $h_0=\dim \Hr^0(\n,M)^\t$, $h_1=\dim \Hr^1(\n,M)^\t$ and $\dim\Lambda^a(\t^*)=1,2,1$ for $a=0,1,2$:
\[
\dim \Hr^n=h_0\dim\Lambda^n(\t^*)+h_1\dim\Lambda^{n-1}(\t^*).
\]
That is $\dim \Hr^0=h_0$, $\dim \Hr^1=2h_0+h_1$, $\dim \Hr^2=h_0+2h_1$, $\dim \Hr^3=h_1$, and $\dim \Hr^n=0$ for $n\ge4$. For $\mu=\lambda$: $(h_0,h_1)=(1,0)$, giving $(1,2,1,0)$. For $(\lambda,\mu)$ resonant: $(h_0,h_1)=(1,1)$, giving $(1,3,3,1)$. Otherwise $(0,0)$.

The structure formula is the formula $\dim \Hr^n=h_0\dim\Lambda^n(\t^*)+h_1\dim\Lambda^{n-1}(\t^*)$ read at the level of spaces (Proposition~\ref{prop:n}(i)), and the vanishing for $n\ge4$ holds because $\Hr^p(\n,M)^{\t}=0$ for $p\ge2$ and $\dim\t=2$.

\emph{Parity.} The cochain parity is the parity of the value minus that of the arguments. The generator of $\Hr^0(\n,M)^\t$ is the functional dual to $a_\Delta$ (resp.\ $c_{k-1}$), which is even, since $a_\Delta,c_{k-1}$ are even; the classes of $\t^*$ are even; and the class in $\Hr^1(\n,M)^\t$ pairs the odd vectors $b^\mp_{k-1}$ with the odd generators $u_\pm$, hence is even. No odd weight vector of weight $(\mu;0)$ occurs in $K_0,K_1$, so all classes are even. The multiplicative statement \textup{(3)} is proved in Section~\ref{sec:rep} (Proposition~\ref{prop:rep}). \qed

\subsection{Explicit representatives in degrees $1$, $2$ and $3$}\label{sec:rep}

The isomorphisms above describe the classes only abstractly. We now exhibit cocycles on $\g$ itself representing them, using the cochains $\kappa,\rho,\omega,A_k,\overline\Upsilon_k$ of Section~\ref{sec:results}. The argument rests on three lemmas: the cocycle property of $\kappa$ and $\rho$, the invariance of $A_k$ together with the cocycle $\overline\Upsilon_k$, and a detection principle. Proposition~\ref{prop:rep} then follows.

\begin{lemma}[$\kappa$ and $\rho$ are cocycles]\label{lem:kr}
$\kappa$, $\rho$ are even $1$-cocycles of $\g$ with values in $\Oh$, and $\omega=\kappa\cup\rho$ is an even $2$-cocycle.
\end{lemma}
\begin{proof}
$\kappa$ and $\rho$ are even $1$-cocycles of $\g$ with values in $\Oh$, with $\g$ acting by $X\cdot f=X(f)$. Consequently, for every $\lambda$ they are even $1$-cocycles with values in $\D^{\,2}_{\lambda,\lambda}$, a function being identified with the corresponding multiplication operator (indeed $[\Lie^\lambda_X,f]=X(f)$); both cocycles have polynomial values.

Put $R(G)=\eb_1\eb_2G$. Since $\eb_i^{\,2}=-\partial_x$ and $\eb_2\eb_1=-\eb_1\eb_2$, Lemma~\ref{lem:g0}(v) gives, for $\eb_\pm=\eb_1\pm i\eb_2$,
\[
[X_G,\eb_\pm]=-\tfrac12\bigl(G'\pm i\,R(G)\bigr)\,\eb_\pm=:c_\pm(G)\,\eb_\pm .
\]
Indeed, $$[X_G,\eb_1+i\eb_2]=\frac12[(-G'-iR)\eb_1+(R-iG')\eb_2]=\frac12(-G'-iR)(\eb_1+i\eb_2);$$ similarly for $\eb_-$. The Jacobi identity for $X_G,X_H,\eb_\pm$ yields
\[
c_\pm(\{G,H\})=X_G\bigl(c_\pm(H)\bigr)-(-1)^{|G||H|}X_H\bigl(c_\pm(G)\bigr),
\]
because the quadratic terms $$(-1)^{|G||H|}c_\pm(H)c_\pm(G)-c_\pm(G)c_\pm(H)$$ cancel by supercommutativity of $\Oh$. So $c_\pm$ are $1$-cocycles with values in $\Oh$, and so are $$\kappa=-(c_++c_-)\quad\text{and}\quad \rho=i(c_+-c_-).$$ Both are even. As a check, $$\rho(\{X_x,X_{x^2}\})=\rho(X_{x^2})=2\theta_1\theta_2=X_x(\rho(X_{x^2})).$$ (Alternatively, for $\kappa$: expanding $[L^\lambda_{X_G},L^\lambda_{X_H}]=L^\lambda_{[X_G,X_H]}$ in powers of $\lambda$, the coefficient of $\lambda$ is the cocycle identity.)

Finally $\omega=\kappa\cup\rho$ is a $2$-cocycle by the Leibniz formula of Section~\ref{sec:cup}, since $\delta\kappa=\delta\rho=0$.
\end{proof}

\begin{lemma}[The operator $A_k$ and the cocycle $\overline\Upsilon_k$]\label{lem:Ak}
Let $k\ge1$, $\lambda\in\C$, $\nu=\lambda+\frac k2$ and $\mu=\lambda+k$. Then, for all $G$ with $X_G\in\g$,
\[
X_G\cdot A_k=\nu\,\overline\Upsilon_k(X_G)\quad\text{in }\D^{\,2}_{\lambda,\lambda+k}.
\]
Consequently:
\begin{enumerate}[label=\textup{(\roman*)},leftmargin=*]
\item $\overline\Upsilon_k$ is an even $1$-cocycle with values in $\D^{\,2}_{\lambda,\lambda+k}$, for every $\lambda$;
\item $A_k$ is $\g$-invariant if and only if $\nu=0$, that is $(\lambda,\mu)=(-\frac k2,\frac k2)$.
\end{enumerate}
\end{lemma}
\begin{proof}
Both sides are linear in $G$, so it suffices to check them on a basis of $\g$. Put $B=\eb_1\eb_2$, $m=k-1$ and $B_m=\partial_x^mB$. Since $\eb_2^{\,2}=-\partial_x$, we have $A_k=(-1)^mB_m$ and $\eb_a^{\,2k-1}=(-1)^m\eb_a\partial_x^m$. Directly from the formula, $\overline\Upsilon_k(Q_1)=\eb_2^{\,2k-1}$ and $\overline\Upsilon_k(Q_2)=-\eb_1^{\,2k-1}$ (here $G=x\theta_a$, $G'=\theta_a$, $G''=0$), while $\overline\Upsilon_k$ vanishes on $X_1$, $X_x$, $z$, $X_{\theta_1}$, $X_{\theta_2}$, since for these $G''=0$ and $G'$ is a constant ($\eb_i(G')=0$).
\begin{itemize}[leftmargin=*]
\item $X_1$, $X_{\theta_a}$: $\eb_i$ commutes with them (Lemma~\ref{lem:g0}(v)) and $G'=0$, so $X_G\cdot A_k=0$.
\item $X_x$: $X_x\cdot B_m=[X_x,B_m]+(\mu-\lambda)B_m=(-k+k)B_m=0$ for every $\lambda$, since each of the $2k$ factors $\eb$ (counting $\partial_x=-\eb_1^2$ as two) has weight $-\frac12$ under $\mathrm{ad}\,X_x$.
\item $z$: $[z,B]=[z,\eb_1]\eb_2+\eb_1[z,\eb_2]=-\frac12\eb_2^{\,2}+\frac12\eb_1^{\,2}=0$, $[z,\partial_x]=0$ and $z'=0$, so $z\cdot B_m=0$.
\item $Q_1$ ($G=x\theta_1$, $G'=\theta_1$): from $[X_G,\eb_1]=\frac12(-\theta_1\eb_1+\theta_2\eb_2)$ and $[X_G,\eb_2]=-\frac12(\theta_2\eb_1+\theta_1\eb_2)$ one gets $[X_G,B]=-\theta_1B+\frac12\eb_2$; moreover $B\circ\theta_1=\theta_1B-\eb_2$ and $[X_G,\partial_x]=-\theta_1\partial_x-\frac12\eb_1$. Using $\eb_1B=-\partial_x\eb_2$ we obtain
\[
[X_G,B_m]=-(m+1)\theta_1B_m+\tfrac{m+1}2\partial_x^m\eb_2,\qquad B_m\circ\theta_1=\theta_1B_m-\partial_x^m\eb_2 .
\]
Hence $Q_1\cdot B_m=[X_G,B_m]+\mu\theta_1B_m-\lambda B_m\theta_1=(\mu-\lambda-m-1)\,\theta_1B_m+\bigl(\tfrac{m+1}2+\lambda\bigr)\partial_x^m\eb_2$. For $\mu-\lambda=k$ and $m=k-1$ the first coefficient vanishes and the second equals $\nu$. Hence $Q_1\cdot B_m=\nu\,\partial_x^m\eb_2$, so $$Q_1\cdot A_k=(-1)^m\nu\,\partial_x^m\eb_2=\nu\,\eb_2^{\,2k-1}=\nu\,\overline\Upsilon_k(Q_1).$$
\item $Q_2$: the exchange of the indices $1$ and $2$ preserves $\sigma_2$, sends $Q_1$ to $Q_2$, $B$ to $-B$ and $A_k$ to $-A_k$, and $\eb_2^{\,2k-1}$ to $\eb_1^{\,2k-1}$. Hence $Q_2\cdot A_k=-\nu\,\eb_1^{\,2k-1}=\nu\,\overline\Upsilon_k(Q_2)$.
\item $e$: $e=4Q_1^2$ gives $$e\cdot A_k=4\nu\,Q_1\cdot\eb_2^{\,2k-1}$$ Put $m=k-1$, $G=x\theta_1$, $B=\eb_1\eb_2$, and recall $\mu-\lambda=k$. For an odd operator $A$ one has $$Q_1\cdot A=[X_G,A]+\mu\theta_1A+\lambda A\theta_1$$ (anticommutator). Apply this to $$A=\eb_2^{\,2k-1}=(-1)^m\eb_2\partial_x^m,$$ using $$[X_G,\eb_2]=-\frac12(\theta_2\eb_1+\theta_1\eb_2)$$ (Lemma~\ref{lem:g0}(v)), $$[X_G,\partial_x^m]=-m\theta_1\partial_x^m-\frac m2\eb_1\partial_x^{m-1},\quad \eb_2\theta_1=-\theta_1\eb_2\quad\text{and}\quad \eb_2\eb_1=-B.$$ The coefficient of $\theta_1\eb_2\partial_x^m$ is $$-\frac12-m+(\mu-\lambda)=\frac12,$$ and one obtains
\[
Q_1\cdot\eb_2^{\,2k-1}=(-1)^m\Bigl(-\tfrac12\theta_2\eb_1\partial_x^m+\tfrac12\theta_1\eb_2\partial_x^m-\tfrac m2B\partial_x^{m-1}\Bigr).
\]
Since $$\eb_a^{\,2k-1}=(-1)^m\eb_a\partial_x^m\quad\text{and}\quad \eb_1\eb_2^{\,2k-3}=(-1)^{m-1}B\partial_x^{m-1},$$ this gives
\[
e\cdot A_k=\nu\Bigl(2(k-1)\,\eb_1\eb_2^{\,2k-3}-2\theta_2\eb_1^{\,2k-1}+2\theta_1\eb_2^{\,2k-1}\Bigr)=\nu\,\overline\Upsilon_k(e),
\]
because $G=x^2$ has $G''=2$, $\eb_2(G')=-2\theta_2$ and $\eb_1(G')=-2\theta_1$.
\end{itemize}
This proves the formula. \emph{Cocycle.} $\delta(\delta A_k)=0$ gives $\nu\,\delta\overline\Upsilon_k=0$. Each coefficient of $\delta\overline\Upsilon_k$ applied to a monomial is a polynomial in $\lambda$ (the operators $\overline\Upsilon_k(X_G)$ do not depend on $\lambda$), vanishing for $\nu\neq0$, hence identically. This is (i). For (ii), $\overline\Upsilon_k(Q_1)=\eb_2^{\,2k-1}\ne0$, so $X_G\cdot A_k=0$ for all $G$ if and only if $\nu=0$.
\end{proof}

\begin{lemma}[Detection principle]\label{lem:detect}
The evaluation $$\ev:\D^{\,2}_{\lambda,\mu}\to M,\qquad \ev(A)(F)=(AF)(0),$$ is $\g_0$-equivariant and is the map entering the isomorphism of Proposition~\ref{prop:comp}. Let $\Upsilon\in Z^n(\g,\D^{\,2}_{\lambda,\mu})$ and let $\pi$ be the projection onto the $\t$-weight-zero part. Then:
\begin{enumerate}[label=\textup{(\roman*)},leftmargin=*]
\item $\pi(\ev\circ\Upsilon|_{\g_0})$ is a cocycle of $\bigl(\Lambda\t^*\otimes C(\n,M)\bigr)^\t=\Lambda\t^*\otimes C(\n,M)^\t$, whose differential is $1\otimes d_\n$;
\item this complex is the direct sum over $a$ of the subcomplexes $\Lambda^a\t^*\otimes C^{\bullet}(\n,M)^\t$, so the decomposition into components is canonical. The class $[\Upsilon]_a\in\Lambda^a\t^*\otimes H^{n-a}(\n,M)^\t$ of the component of $\ev\circ\Upsilon$ in $\Lambda^a\t^*\otimes C^{n-a}(\n,M)^\t$ depends only on $[\Upsilon]$, and these classes give the decomposition of Proposition~\ref{prop:n}(i). In particular $[\Upsilon]\ne0$ as soon as one component is not a coboundary;
\item $\ev(f\circ A)=f(0)\,\ev(A)$ for $f\in\Oh$.
\end{enumerate}
\end{lemma}
\begin{proof}
For $X\in\g_0$, $(XG)(0)=0$, and $(\Lie^\mu_XG)(0)=\mu G(0)$ for $X=X_x$ and $0$ for the other generators of $\g_0$, which is the action on $\C_\mu$: so $\ev$ is $\g_0$-equivariant, and the isomorphism of Proposition~\ref{prop:comp} is restriction to $\g_0$ followed by $\ev$. Then $\ev\circ\Upsilon|_{\g_0}$ is a cocycle of $C(\g_0,M)$; the projection $\pi$ is a chain map ($d$ commutes with $L_t$) inducing the identity on cohomology (Proposition~\ref{prop:n}, Step~1), which gives (i). Since $\t$ is abelian it acts trivially on $\Lambda\t^*$, and $d=1\otimes d_\n$ on invariants preserves the degree $a$ in $\Lambda^a\t^*$: the complex of invariants is a tensor product of complexes, $\Lambda\t^*$ with zero differential and $C(\n,M)^\t$, hence it splits canonically as the direct sum of the subcomplexes $\Lambda^a\t^*\otimes C^\bullet(\n,M)^\t$. Each projection onto such a summand is a chain map, so it induces a well-defined map on cohomology; this is (ii). Finally (iii) is the identity $(f\circ A)(F)(0)=f(0)\,(AF)(0)$.
\end{proof}

\begin{proposition}[Representatives]\label{prop:rep}
\begin{enumerate}[label=\textup{(\alph*)},leftmargin=*]
\item Let $\mu=\lambda$. Then $[\kappa],[\rho]$ is a basis of $\Hr^1$ and $[\omega]$ spans $\Hr^2$. Moreover $\Hr^\bullet(\g,\D^{\,2}_{\lambda,\lambda})\cong\Lambda(\kappa,\rho)$, the exterior algebra on two generators for the cup product.
\item Let $(\lambda,\mu)=(-k/2,k/2)$ with $k\ge1$. Then $\Hr^0=\C A_k$; $\Hr^1$ has basis $\kappa A_k,\ \rho A_k,\ \overline\Upsilon_k$; $\Hr^2$ has basis $\omega A_k,\ \kappa\cup\overline\Upsilon_k,\ \rho\cup\overline\Upsilon_k$, where
\begin{align*}
(\omega A_k)(X_G,X_H)&=\omega(X_G,X_H)\circ\eb_1\eb_2^{\,2k-1},\\
(\kappa\cup\overline\Upsilon_k)(X_G,X_H)&=G'\,\overline\Upsilon_k(X_H)-(-1)^{|G||H|}H'\,\overline\Upsilon_k(X_G),\\
(\rho\cup\overline\Upsilon_k)(X_G,X_H)&=\eb_1\eb_2(G)\,\overline\Upsilon_k(X_H)-(-1)^{|G||H|}\eb_1\eb_2(H)\,\overline\Upsilon_k(X_G);
\end{align*}
and $\Hr^3$ is spanned by $\kappa\cup\rho\cup\overline\Upsilon_k$. In particular $\Hr^\bullet(\g,\D^{\,2}_{-k/2,k/2})$ is a free module of rank $2$ over $\Lambda(\kappa,\rho)$, with generators $A_k$ (degree $0$) and $\overline\Upsilon_k$ (degree $1$).
\end{enumerate}
\end{proposition}

\begin{proof}
(a) By Lemma~\ref{lem:kr}, $\kappa,\rho,\omega$ are cocycles. Let $\xi_0=\ev(1)$, the functional $F\mapsto F(0)$. Then $$\kappa(X_x)=1,\quad \kappa(z)=0,\quad \rho(X_x)=\eb_1\eb_2(x)=0\quad\text{and} \quad \rho(z)=\eb_1\eb_2(\theta_1\theta_2)=-1,$$ so by Lemma~\ref{lem:detect} the classes $[\kappa],[\rho],[\omega]$ have components $\varepsilon_1\otimes\xi_0$, $-\varepsilon_2\otimes\xi_0$ and $\omega(X_x,z)=-1$, that is $-\varepsilon_1\wedge\varepsilon_2\otimes\xi_0$, where $\varepsilon_1,\varepsilon_2$ is the basis of $\t^*$ dual to $(X_x,z)$. These are nonzero, and by Theorem~\ref{thm:main} (dimensions $2$ and $1$) they form bases. The multiplicative statement follows because $\kappa\cup\kappa=\rho\cup\rho=0$ and $\omega=\kappa\cup\rho\ne0$.

(b) Write $\overline\Upsilon=\overline\Upsilon_k$. By Proposition~\ref{prop:n} and Proposition~\ref{prop:comp}, $\Hr^0$ is one-dimensional, spanned by the invariant operator $A$ with $\ev(A)$ dual to $c_{k-1}$. Since $\ev(A_k)(F)=(-1)^k(k-1)!\times(\text{coefficient of }x^{k-1}\theta_1\theta_2\text{ in }F)\neq0$, and $A_k$ is invariant by Lemma~\ref{lem:Ak}(ii), we get $\Hr^0=\C A_k$; consequently $\kappa A_k$ and $\rho A_k$ are cocycles (as in \cite{BFBo}).

Next, $$\overline\Upsilon(X_x)=\overline\Upsilon(z)=0,\quad \overline\Upsilon(Q_1)=\eb_2^{\,2k-1}\quad\text{and}\quad \overline\Upsilon(Q_2)=-\eb_1^{\,2k-1}.$$ Since $\ev(\eb_a^{\,2k-1})(F)=c\,\beta_a(F)$, with $c=(-1)^{k-1}(k-1)!$ and $\beta_a(F)$ the coefficient of $x^{k-1}\theta_a$ in $F$, we get $$\ev(\overline\Upsilon(Q_+))=c(\beta_2-i\beta_1)\quad\text{and} \ev(\overline\Upsilon(Q_-))=c(\beta_2+i\beta_1).$$ In the Koszul model of Proposition~\ref{prop:n}, with the identification fixed there, this is the cochain $\varphi$ with $\varphi(b^-_{k-1}u_+)=-2ic$ and $\varphi(b^+_{k-1}u_-)=2ic$. The chain $b^-_{k-1}u_+-b^+_{k-1}u_-$ (that is, $(\alpha,\beta)=(1,-1)$ in the notation of the proof of Proposition~\ref{prop:n}) is a cycle because $\alpha+\beta=0$ and $\nu_k=0$, and it generates $H_1$; the value of $\varphi$ on it is $-4ic\neq0$, so $[\overline\Upsilon|_\n]$ spans $H^1(\n,M)^\t=\C\xi_1$.

Now $\kappa(Q_a)$, $\rho(Q_a)$ are functions vanishing at the origin, so by Lemma~\ref{lem:detect} they contribute nothing against $Q_a$. Hence the components are: $$\kappa A_k\mapsto\varepsilon_1\otimes\xi_0'\quad\text{and}\quad\rho A_k\mapsto-\varepsilon_2\otimes\xi_0'\quad (\xi_0'=\ev(A_k)),$$$$ \overline\Upsilon\mapsto\xi_1,\quad\omega A_k\mapsto-\varepsilon_1\wedge\varepsilon_2\otimes\xi_0',\quad\kappa\cup\overline\Upsilon\mapsto\varepsilon_1\otimes\xi_1,\quad\rho\cup\overline\Upsilon\mapsto-\varepsilon_2\otimes\xi_1$$ (up to nonzero scalars depending on sign conventions, which do not affect linear independence), and $$\kappa\cup\rho\cup\overline\Upsilon\mapsto-\varepsilon_1\wedge\varepsilon_2\otimes\xi_1.$$ They lie in distinct bidegrees or involve distinct $\varepsilon_i$, so they are independent, and by the dimensions of Theorem~\ref{thm:main} they form bases. The module statement is the same independence read over $\Lambda(\kappa,\rho)$.
\end{proof}

\begin{remark}
By Theorem~\ref{thm:main} the cocycle $\widetilde\Upsilon_{\lambda,\lambda}$ of \cite{BFBo} is cohomologous to $a\kappa+b\rho$ for some constants $a,b$ (for $\lambda=0$ one has $\widetilde\Upsilon_{0,0}=\rho$, so $(a,b)=(0,1)$). Note that $\overline\Upsilon_k$ vanishes on $\t$, $X_1$, $X_{\theta_1}$, $X_{\theta_2}$ and is supported on $\n=\mathrm{Span}(e,Q_1,Q_2)$.
\end{remark}

\subsection{Proof of Proposition~\ref{prop:check}}
The proofs of Propositions~\ref{prop:comp} and~\ref{prop:n} use only the following: $\g=\g_0\oplus\p'$ with $\p'$ a subalgebra and $U\g$ free over $U\g_0$; $\g_0=\t\ltimes\n$ with $\t$ acting semisimply on the jet module; and the structure of $U(\n)$ and of the jet module. They apply verbatim in both cases, with $\p'=\langle X_1\rangle$ for $\sltwo$ and $\p'=\langle X_1,X_\theta\rangle$ for $\osp(1|2)$ (where $X_\theta^2=\frac14X_1$), and with $\t=\langle X_x\rangle$, so $\dim\t=1$. Hence, for $J=\Fh_\lambda$ and $M=\Hom_{\mathrm{cont}}(J,\C_\mu)$,
\[
\Hr^n\simeq\Lambda^n(\t^*)\otimes \Hr^0(\n,M)^{\t}\ \oplus\ \Lambda^{n-1}(\t^*)\otimes \Hr^1(\n,M)^{\t},
\]
with $\dim\Lambda^a(\t^*)=1,1$ for $a=0,1$. In both cases $U(\n)$ is a polynomial algebra in one generator, so the Koszul resolution has length $1$: $\Hr^p(\n,M)=0$ for $p\ge2$, $\Hr^0(\n,M)^\t$ is dual to the weight-$\mu$ part of $J/\n J$, and $\Hr^1(\n,M)^\t$ is dual to the weight-$\mu$ part of the kernel of the generator, shifted by the weight of the Koszul generator $u$. Put $\Delta=\mu-\lambda$ and $(h_0,h_1)=(\dim\Hr^0(\n,M)^\t,\dim\Hr^1(\n,M)^\t)$. Then $\dim\Hr^0=h_0$, $\dim\Hr^1=h_0+h_1$, $\dim\Hr^2=h_1$, and $\Hr^n=0$ for $n\ge3$.

\emph{(a) $\sltwo$.} Here $\n=\langle e\rangle$ with $e=X_{x^2}$, $U(\n)=\C[e]$, and the resolution is $0\to U\to U\to\C\to0$, $1\mapsto e$ (so $u$ has $X_x$-weight $1$). The jet module has basis $a_j=x^j$ with $X_xa_j=(j+\lambda)a_j$ and $ea_j=(j+2\lambda)a_{j+1}$. The weight-$\mu$ part of $J$ is $\C a_\Delta$ if $\Delta\in\N$ and $0$ otherwise, and $ea_{\Delta-1}=(\Delta-1+2\lambda)a_\Delta$. Hence $(J/eJ)_\mu\ne0$ if and only if $\Delta=0$, or $\Delta=k\ge1$ and $2\lambda+k-1=0$. Likewise $\ker e$ in weight $\mu-1$ is $\C a_{\Delta-1}$ with $\Delta\ge1$ and $\Delta-1+2\lambda=0$. So $(h_0,h_1)=(1,0)$ for $\mu=\lambda$, $(1,1)$ for $(\lambda,\mu)=(\frac{1-k}2,\frac{1+k}2)$, $k\ge1$, and $(0,0)$ otherwise: this gives the Poincar\'e polynomials $1+t$, $1+2t+t^2$ and $0$. The invariant operator is $\partial_x^k$ (the Bol operator): $\ev(\partial_x^k)$ is dual to $a_k$, and $X_G\cdot\partial_x^k$ is computed by the Leibniz rule, using $G^{(3)}=0$:
\[
X_G\cdot\partial_x^k=(\lambda+k)G'\partial_x^k-\Bigl(kG'\partial_x^k+\tbinom k2G''\partial_x^{k-1}\Bigr)-\lambda\Bigl(G'\partial_x^k+kG''\partial_x^{k-1}\Bigr)=-\tfrac k2(2\lambda+k-1)G''\partial_x^{k-1}.
\]
Thus $X_G\mapsto G''\partial_x^{k-1}$ is a cocycle for every $\lambda$ (same polynomial-in-$\lambda$ argument as in Lemma~\ref{lem:Ak}), and in the resonant case it is detected by $\ev(G''\partial_x^{k-1})=2\,\ev(\partial_x^{k-1})$ at $G=x^2$, which is dual to $a_{k-1}$, a generator of $\ker e$. Together with $\kappa\partial_x^k$ (detected in $\t^*\otimes\Hr^0(\n,M)^\t$, as in Lemma~\ref{lem:detect}) this gives a basis of $\Hr^1$.

\emph{(b) $\osp(1|2)$.} Here $\n=\langle e,Q\rangle$ with $Q=X_{x\theta}$, $[Q,Q]=\frac12e$, so $Q^2=\frac14e$ and $U(\n)=\C[Q]$ with the resolution $0\to U\to U\to\C\to0$, $1\mapsto Q$ (so $u$ is odd, of $X_x$-weight $\frac12$). The jet module has basis $a_j=x^j$ (even) and $b_j=x^j\theta$ (odd), with $X_x$-weights $j+\lambda$ and $j+\frac12+\lambda$, and, as in Lemma~\ref{lem:g0} with a single odd variable,
\[
Qa_j=\nu_jb_j,\qquad Qb_j=\tfrac12a_{j+1},\qquad \nu_j=\tfrac j2+\lambda.
\]
If $\Delta\in\N$, $\Delta\ge1$, then $a_\Delta=2Qb_{\Delta-1}\in QJ$ and $\ker Q$ has no element of weight $\mu-\frac12$ ($Qb_{\Delta-1}\neq0$); if $\Delta=0$, $a_0$ survives in $J/QJ$ and $\ker Q$ has nothing in weight $\lambda-\frac12$. If $\Delta=j+\frac12$ with $j\in\N$, then $b_j$ survives in $J/QJ$ if and only if $\nu_j=0$, and $a_j$ lies in $\ker Q$ in weight $\mu-\frac12$ if and only if $\nu_j=0$; otherwise there is no contribution. The condition $\nu_j=0$ means $(\lambda,\mu)=(-\frac j2,\frac{j+1}2)=(\frac{1-k}2,\frac k2)$ with $k=j+1$. Hence $(h_0,h_1)=(1,0)$ for $\mu=\lambda$, $(1,1)$ in the resonant case and $(0,0)$ otherwise, giving the stated Poincar\'e polynomials. In the resonant case the generator of $\Hr^0(\n,M)^\t$ is dual to the odd vector $b_{k-1}$, and the class of $\Hr^1(\n,M)^\t$ is represented by the cochain $Q\mapsto a_{k-1}^*$ (even value, odd argument), so all these classes are odd. \qed

\section*{Concluding remarks}
The vanishing of $\Hr^n(\osp(2|2),\D^{\,2}_{\lambda,\mu})$ for $n\ge4$ is governed by $\dim\t=2$ and by the fact that only $\Hr^0$ and $\Hr^1$ of $\n$ survive in weight zero, not by the global dimension of $U(\n)$. Whether the strategy extends to $\osp(n|2)$, $n\ge3$, and the link between $\Hr^2$ and deformations of the module of symbols are left open.

\end{document}